\documentclass[11pt,a4paper]{article}
\usepackage[T1]{fontenc}
\usepackage{lmodern}
\usepackage{amsmath,amssymb,amsthm,mathtools}
\usepackage{microtype}
\usepackage{tikz-cd}
\ifdefined\pdfglyphtounicode
  \pdfglyphtounicode{radicalbig}{221A}
  \pdfglyphtounicode{radicalBig}{221A}
  \pdfglyphtounicode{radicalbigg}{221A}
  \pdfglyphtounicode{radicalBigg}{221A}
\fi
\usepackage[margin=30mm,top=29mm,bottom=30mm,headheight=15pt,headsep=8mm]{geometry}
\usepackage{enumitem,fancyhdr,needspace}
\usepackage[hidelinks,bookmarksnumbered=true]{hyperref}
\hypersetup{pdftitle={A separable C*-algebra with the local lifting property but without the lifting property},
 pdfauthor={Zhe Dong and Jicheng Tao},
 pdfsubject={Kirchberg's conjecture D and controllability of operator spaces},
 pdfkeywords={local lifting property, lifting property, weak expectation property, amenable traces, controllability}}
\setlist[enumerate]{label=\textup{(\roman*)},leftmargin=2.3em,itemsep=2pt,topsep=4pt,parsep=0pt}
\allowdisplaybreaks[1]

\newtheorem{thm}{Theorem}[section]
\newtheorem{prop}[thm]{Proposition}
\newtheorem{lem}[thm]{Lemma}
\theoremstyle{definition}
\newtheorem{defn}[thm]{Definition}
\numberwithin{equation}{section}
\newcommand{\otm}{\otimes_{\min}}
\newcommand{\otM}{\otimes_{\max}}
\newcommand{\cb}{\mathrm{cb}}
\newcommand{\dcb}{d_{\cb}}
\newcommand{\Tr}{\operatorname{Tr}}
\newcommand{\tr}{\operatorname{tr}}
\newcommand{\id}{\operatorname{id}}
\newcommand{\diag}{\operatorname{diag}}
\newcommand{\spn}{\operatorname{span}}
\newcommand{\MAX}{\operatorname{MAX}}
\newcommand{\arx}[1]{\href{https://arxiv.org/abs/#1}{arXiv:#1}}
\newcommand{\gapt}{10^{-6}}
\newcommand{\AP}{A_{\mathrm P}}
\newcommand{\U}{\mathcal U}
\newcommand{\HS}{S_2}
\newcommand{\eps}{\varepsilon}
\newcommand{\ol}{\overline}

\title{\bfseries\LARGE A separable \(C^*\)-algebra with the local lifting\\[2pt]
property but without the lifting property}
\author{Zhe Dong and Jicheng Tao}
\date{}
\begin{document}
\maketitle

\begin{abstract}
We give a negative answer to Kirchberg's conjecture~D.
A separable unital \(C^*\)-algebra can have both the weak expectation
property and the local lifting property while failing the lifting
property. Our counterexample arises from a construction of Pisier.
The proof rests on a uniform lower bound strictly greater than one
for the completely bounded Banach--Mazur distance from
\(\operatorname{MAX}(\ell_1^3)\) to any three-dimensional controllable
operator space. This bound also proves Pisier's conjecture that
\(\operatorname{MAX}(\ell_1^n)\) is not controllable for \(n\ge 3\).
\end{abstract}

\smallskip
\noindent{\small\textit{Keywords.}
Lifting property, local lifting property, weak expectation property, $C^*$-algebra.}

\noindent{\small\textit{2020 Mathematics Subject Classification.}
Primary 46L06, 46L07. Secondary 46L05, 46L54.}

\section{Introduction}\label{sec:intro}

Let \(A\) be a unital \(C^*\)-algebra, \(B\) a \(C^*\)-algebra, \(J\) a closed two-sided ideal
of \(B\), and \(q:B\to B/J\) the quotient map. We call a completely positive
contraction (c.c.p.\ map) \(\varphi:A\to B/J\) \emph{liftable} if
\(q\circ\psi=\varphi\) for some c.c.p.\ map \(\psi:A\to B\).
It is \emph{locally liftable} if for each finite-dimensional operator
system \(E\subset A\) there is a c.c.p.\ map \(\psi:E\to B\) with
\(q\circ\psi=\varphi|_E\), as in the diagram
\[
\begin{tikzcd}[row sep=1.75em, column sep=0.2em]
   &         &                     &[2.05em] B \arrow[d,"q"] \\
 E \arrow[urrr,dashed,"\psi"] & \subset & A \arrow[r,"\varphi"'] & B/J\mathrlap{.}
\end{tikzcd}
\]
A unital \(C^*\)-algebra \(A\) has the \emph{lifting property} (LP)
if every c.c.p.\ map from \(A\) into any quotient \(B/J\) is liftable.
Requiring only local liftability gives the \emph{local lifting property}
(LLP). For nonunital algebras we apply these definitions to the
unitization. For the LLP one may equivalently test unital completely
positive (u.c.p.) maps and require u.c.p.\ lifts when \(B\) is unital.
The same equivalence holds for the LP when \(A\) is separable (see Lemma~13.1.2 in~\cite{BO}).

In the last section of his 1993 paper
\cite{K}, Kirchberg formulated the following assertion as conjecture D.
\begin{quote}
\itshape Every separable \(C^*\)-algebra with the local lifting
property has the lifting property.
\end{quote}
We answer it in the negative, even for unital algebras with the weak expectation property (Theorem~\ref{thm:main}).

\subsection{Origins and related results}

In 1976, Choi and Effros proved the lifting theorem for
separable nuclear \(C^*\)-algebras (Theorem~3.10 in~\cite{CE}). In 1985, Effros and Haagerup
\cite{EH} studied the relation between lifting on finite-dimensional subspaces,
tensor products and local reflexivity.
Kirchberg proved that the full group \(C^*\)-algebra
\(C^*(\mathbb F_\infty)\) of the free group on countably many
generators has the LP (Lemma~3.3 in~\cite{K94}).
Kirchberg's tensor product characterizations of the LLP and Lance's
weak expectation property (WEP) are
\begin{equation}\label{eq:kir}
\begin{aligned}
 A\text{ has the LLP}&\quad\Longleftrightarrow\quad
          A\otm B(\ell_2)=A\otM B(\ell_2),\\
 A\text{ has the WEP}&\quad\Longleftrightarrow\quad
          A\otm C^*(\mathbb{F}_\infty)=A\otM C^*(\mathbb{F}_\infty).
\end{aligned}
\end{equation}
Throughout, equality means that the identity on the algebraic tensor
product is isometric for the two norms. See \cite{BO,K}.

Brown and Ozawa illustrate the role of
separability with the commutative \(C^*\)-algebra \(\ell^\infty/c_0\) (Remark~13.1.5 in~\cite{BO}).
This nonseparable algebra is nuclear and hence has the LLP by
\eqref{eq:kir}. It fails the LP because its identity map has no bounded
linear lift through the quotient map \(\ell^\infty\to\ell^\infty/c_0\)
(see Exercise~13.1.1 in~\cite{BO}). Gould \cite{G} showed that the full group
algebra of an uncountable discrete abelian group also has the LLP
and fails the LP.

For separable \(C^*\)-algebras, Kirchberg \cite{K} showed that an
affirmative answer to the QWEP conjecture would imply the equivalence
of the LP and the LLP (see also Remark~13.1.5 in~\cite{BO}). The QWEP
conjecture asserts that every \(C^*\)-algebra is a quotient of one
with the WEP. Among Kirchberg's equivalent conjectures B1--B7
are the embedding problem posed by Connes in 1976 \cite{Connes}
and the tensor norm equality
\[
 C^*(\mathbb{F}_\infty)\otm C^*(\mathbb{F}_\infty)
     = C^*(\mathbb{F}_\infty)\otM C^*(\mathbb{F}_\infty)
\]
(see \cite{K} and Theorem~13.3.1 in~\cite{BO}). These assertions are
equivalent to the QWEP conjecture. Since the implication runs from
them to conjecture~D, the negative solution of the Connes embedding
problem obtained from \(\mathrm{MIP}^*=\mathrm{RE}\) by Ji, Natarajan,
Vidick, Wright and Yuen \cite{JNVWY} left conjecture~D undecided. We use the negative solution of the embedding
problem in its tracial form (Proposition~2.15 in~\cite{Man}).

Boca's result on lifting identity maps (Proposition~7 in~\cite{Boca}),
together with Lemma~3.3 in~\cite{K94}, implies stability of the LP
under countable full free products of separable unital \(C^*\)-algebras.
Enders and Shulman extended this to amalgamation over finite-dimensional
\(C^*\)-algebras in the separable case (Corollary~4.3 in~\cite{ES}). In the other direction, Ioana,
Spaas and Wiersma \cite{ISW} obtained cohomological obstructions to
lifting for full group algebras of groups with relative property
\((\mathrm T)\). The 2026 preprints of Ioana and Roydor \cite{I,R}
show that \(C^*(\mathbb{F}_2\times\mathbb{F}_2)\) fails the LLP itself.

\subsection{Pisier's results and the remaining question}

Let \(u_1,u_2,\ldots\) be the canonical generators of
\(C^*(\mathbb F_\infty)\). Pisier related conjecture~D to the
geometry of finite-dimensional subspaces of this algebra.

In~\cite{PN}, Pisier constructed a separable nonnuclear \(C^*\)-algebra
with the WEP and the LLP. Theorem~7.2 and Remark~7.3 in~\cite{PN}
allow one to prescribe a sequence of finite-dimensional self-adjoint
subspaces of the cone over \(C^*(\mathbb F_\infty)\). One can choose
the algebra to be unital and to contain copies of each space with
completely bounded distortion arbitrarily close to one. Whether it
has the LP remained open.

By Theorem~1.2 in~\cite{PT}, a separable \(C^*\)-algebra \(A\)
has the LP if and only if the following map is isometric for every
family \((D_i)_{i\in I}\) of \(C^*\)-algebras.
\begin{equation}\label{eq:prod}
 \Phi_A:\ell_\infty(\{D_i\})\otM A
           \longrightarrow \ell_\infty(\{D_i\otM A\}),\qquad
 (d_i)_i\otimes a\longmapsto(d_i\otimes a)_i .
\end{equation}
Equivalently, by Theorem~1.13 in~\cite{PT},
\[
              M\otM A=M\otimes_{\mathrm{nor}}A
              \qquad\text{for every von Neumann algebra }M .
\]
The normal tensor norm uses commuting representations in which
\(M\) acts normally. Requiring \eqref{eq:prod} to be isometric
only for families of QWEP algebras characterizes the LLP
(Remark~1.17 in~\cite{PT}).

Following Pisier, we call a finite-dimensional operator space
\(F\) \emph{controllable} if the closed unit ball of \(C^*(\mathbb F_\infty)\otm F\) is the
orbit of a single tensor under unital endomorphisms of the first
factor (Definitions~3.1 and~3.3 in~\cite{PL}). By Theorem~4.1
in~\cite{PL}, the following two assertions are equivalent.
\begin{enumerate}
\item For separable \(C^*\)-algebras with the WEP, the LLP implies the LP.
\item Every finite-dimensional subspace of \(C^*(\mathbb F_\infty)\)
is controllable.
\end{enumerate}

By Theorem~0.2 in~\cite{PM}, a separable unital \(C^*\)-algebra
\(A\) has the LP if and only if
every max-contraction \(A\to B/J\) into a unital quotient lifts
on each finite-dimensional operator system \(X\subset A\) to a
max-contraction \(v:X\to B\). Such a lift must satisfy
\[
 \|(\id_D\otimes v)t\|_{D\otM B}\le\|t\|_{D\otM A}
 \qquad(t\in D\odot X)
\]
for every \(C^*\)-algebra \(D\), where \(\odot\) denotes the
algebraic tensor product. The norm on the right depends on the
inclusion \(X\subset A\). The LLP does not require local lifts
to satisfy this estimate.

Pisier's criteria left open whether isometry in \eqref{eq:prod} for
QWEP families implies isometry for arbitrary families. By \textup{(i)}
and \textup{(ii)}, a single noncontrollable finite-dimensional subspace
of \(C^*(\mathbb F_\infty)\) would disprove conjecture~D even for
algebras with the WEP. Pisier conjectured that \(\MAX(\ell_1^n)\)
is not controllable for \(n\ge3\) (Remark~3.17 in~\cite{PL}).
It remained to rule out a controlling tensor for the span of three generators.

\subsection{Main results and plan of the proof}

Let \(E=\spn\{u_1,u_2,u_3\}\). For \(a=(a_1,a_2,a_3)\) in a unital
\(C^*\)-algebra \(D\), put
\begin{equation}\label{eq:nu}
 \nu_D(a)=\left\|\sum_{j=1}^3a_j\otimes u_j\right\|_{D\otm C^*(\mathbb F_\infty)},
 \qquad \delta=\gapt .
\end{equation}
We omit the subscript on \(\nu_D\) when \(D=C^*(\mathbb F_\infty)\).

Theorem~\ref{thm:gap} gives triples \(x^{(n)}\) in \(C^*(\mathbb F_\infty)\)
with \(\sup_n\nu(x^{(n)})\le3-\delta\), yet every common preimage
\(z\) satisfies \(\nu(z)\ge3\). Here \(z\) is a common preimage if
for each \(n\) a unital endomorphism sends \(z\) coordinatewise to
\(x^{(n)}\). If \(E\) were controllable, scaling a controlling tensor
by \(3-\delta\) would give a common preimage with \(\nu(z)\le3-\delta\).
Applying the same argument to an isomorphism \(E\to F\) yields the
bound in Theorem~\ref{thm:distance},
\[
           \dcb(E,F)\ge\frac{3}{3-\delta}>1
           \qquad(\dim F=3,\ F\text{ controllable}).
\]

For \(n\ge3\), the first \(n\) generators span a completely isometric
copy of \(\MAX(\ell_1^n)\). The completely contractive coordinate
projection onto \(E\) would send any controlling tensor for this span to one for \(E\).
Thus \(\MAX(\ell_1^n)\) is not controllable for \(n\ge3\), as Pisier conjectured.

The uniform bound is essential. The algebra \(\AP\) obtained from
Pisier's construction in Lemma~\ref{lem:cone} contains copies of \(E\)
with distortion arbitrarily close to one. If \(\AP\) had the LP,
its WEP would make each copy controllable by Proposition~\ref{prop:P},
contradicting the bound. Thus \(\AP\) has the WEP and the LLP but fails
the LP (Theorem~\ref{thm:main}), disproving conjecture~D.

\section{Preliminaries and auxiliary lemmas}\label{sec:pre}

All homomorphisms between unital \(C^*\)-algebras are unital
\(*\)-homomorphisms unless otherwise specified. We write
\(\mathrm{Ball}(X)=\{x\in X:\|x\|\le1\}\) for the closed unit ball
of a normed space \(X\), and \(\U(A)\) for the unitary group of
a unital \(C^*\)-algebra \(A\).
For a linear map \(v:X\to Y\) between operator spaces, put
\[
        \|v\|_{\cb}=\sup_{k\ge1}
          \|\id_{M_k}\otimes v:M_k(X)\to M_k(Y)\|.
\]
For \(X,Y\) of the same finite dimension, their completely bounded
Banach--Mazur distance is
\[
         \dcb(X,Y)=\inf_{v:X\to Y}\|v\|_{\cb}\|v^{-1}\|_{\cb},
\]
where the infimum runs over linear isomorphisms onto \(Y\).
We use the injectivity of the minimal tensor product and the
estimate \(\|v\otimes w\|_{\cb}\le\|v\|_{\cb}\|w\|_{\cb}\)
for completely bounded maps on the respective factors.

\subsection{Subspaces of Pisier's algebra}

We apply Pisier's construction to the span
\(E=\spn\{u_1,u_2,u_3\}\subset C^*(\mathbb F_\infty)\).

\begin{lem}\label{lem:cone}
Pisier's construction yields a separable unital \(C^*\)-algebra
\(\AP\) with the WEP and the LLP such that
\begin{equation}\label{eq:cone}
                 \inf_{\substack{F\subset\AP\\ \dim F=3}}\dcb(E,F)=1 .
\end{equation}
\end{lem}
\begin{proof}
To prescribe a self-adjoint subspace of the cone, put \(f(t)=t\)
on \((0,1]\) and take the constant sequence with value
\[
 Z=f\otimes(E+E^*)\subset C_0((0,1])\otm C^*(\mathbb F_\infty).
\]
Theorem~7.2 and Remark~7.3 in~\cite{PN} give a single separable
unital algebra \(\AP\) with the WEP and the LLP such that for every
\(\eps>0\) there is an isomorphism \(v:Z\to Z'\subset\AP\) with
\(\|v\|_{\cb}\|v^{-1}\|_{\cb}<1+\eps\).

To pass from \(Z\) to \(E\), observe that \(\iota(x)=f\otimes x\)
defines a complete isometry on \(E\). Indeed,
\[
       \|(\id_{M_k}\otimes\iota)x\|
       =\sup_{0<t\le1}\|tx\|=\|x\|\qquad(x\in M_k(E)).
\]
Restricting \(v\) to \(\iota(E)\) now gives
\[
 1\le\dcb(E,v\iota(E))
 \le\|v\iota\|_{\cb}\|(v\iota)^{-1}\|_{\cb}
 \le\|v\|_{\cb}\|v^{-1}\|_{\cb}<1+\eps .
\]
Since \(\eps>0\) was arbitrary, this proves \eqref{eq:cone}.
\end{proof}

\subsection{Lifting and controllability}

\begin{lem}\label{lem:matrix}
If a separable \(C^*\)-algebra \(A\) has the LP, then so does
\(M_m(A)\) for every \(m\ge1\).
\end{lem}
\begin{proof}
Fix a family \((D_i)_{i\in I}\) of \(C^*\)-algebras.
Under the canonical isomorphisms
\[
 D\otM M_m(A)\simeq M_m(D\otM A),\qquad
 M_m\bigl(\ell_\infty(\{D_i\})\bigr)
       \simeq\ell_\infty(\{M_m(D_i)\})
\]
the map \(\Phi_{M_m(A)}\) in \eqref{eq:prod} corresponds to
\(\id_{M_m}\otimes\Phi_A\). By Theorem~1.2 in~\cite{PT},
\(\Phi_A\) is an isometric \(*\)-homomorphism, hence completely
isometric. Thus \(\Phi_{M_m(A)}\) is isometric for every family,
so the same criterion gives the LP for \(M_m(A)\).
\end{proof}

\begin{defn}[Pisier]\label{def:control}
A finite-dimensional operator space \(F\) is \emph{controllable}
if some \(t\in C^*(\mathbb F_\infty)\otm F\) satisfies
\[
 \mathrm{Ball}\bigl(C^*(\mathbb F_\infty)\otm F\bigr)=
 \bigl\{(\theta\otimes\id_F)t:
       \theta\in\operatorname{End}_1(C^*(\mathbb F_\infty))\bigr\},
\]
where \(\operatorname{End}_1\) denotes the unital endomorphisms.
We call \(t\) a controlling tensor.
\end{defn}

\begin{prop}[Pisier]\label{prop:P}
Every finite-dimensional subspace of a separable \(C^*\)-algebra
with the WEP and the LP is controllable.
\end{prop}
\begin{proof}
Let \(F\subset A\) be as in the statement. We may assume that
\(A\) is unital, since unitization preserves both properties
and the matrix norms on \(F\). Apply Theorem~11.5 in~\cite{PT}, \textup{(i)}\(\Rightarrow\)\textup{(ii)},
with \(D=C^*(\mathbb F_\infty)\). The LP gives a tensor
\(t_F\in C^*(\mathbb F_\infty)\odot F\)
whose orbit is the unit ball for the norm inherited from
\(C^*(\mathbb F_\infty)\otM A\).

The WEP identifies this ball with the one in
Definition~\ref{def:control}. Indeed, for \(t\in C^*(\mathbb F_\infty)\odot F\),
\eqref{eq:kir} and injectivity of the minimal tensor product give
\[
 \|t\|_{C^*(\mathbb F_\infty)\otM A}
 =\|t\|_{C^*(\mathbb F_\infty)\otm A}
 =\|t\|_{C^*(\mathbb F_\infty)\otm F} .\qedhere
\]
\end{proof}

\subsection{Hilbert--Schmidt operators}

We write \(\Tr\) for the ordinary trace and
\(\tr_N=N^{-1}\Tr\) for the normalized trace on \(M_N\).
The Hilbert--Schmidt operators \(X:K\to H\) form the Hilbert
space \(\HS(K,H)\) with inner product
\(\langle X,Y\rangle=\Tr(Y^*X)\), linear in the first variable.
We put \(\HS(H)=\HS(H,H)\).

We identify \(H\otimes\ol K\) with \(\HS(K,H)\) by sending
\(x\otimes\ol y\) to the rank-one operator
\(\xi\mapsto\langle\xi,y\rangle x\).
Under this unitary identification, \(A\in B(H)\) and \(B\in B(K)\)
act by
\begin{equation}\label{eq:hs}
             (A\otimes\ol B)X=AXB^*
             \qquad (X\in\HS(K,H)).
\end{equation}
Indeed, on elementary tensors this follows from
\(\langle B^*\xi,y\rangle=\langle\xi,By\rangle\).

\begin{lem}\label{lem:absolute}
For \(X,Y\in\HS(K,H)\),
\[
 \|(XX^*)^{1/2}-(YY^*)^{1/2}\|_2\le\sqrt2\,\|X-Y\|_2 .
\]
\end{lem}
\begin{proof}
First consider self-adjoint Hilbert--Schmidt operators \(R,S\).
Writing each as the difference of its positive and negative parts
gives
\[
 \Tr(|R||S|)-\Tr(RS)=2\Tr(R_+S_-+R_-S_+)\ge0 .
\]
Expanding the squares yields
\(\||R|-|S|\|_2^2\le\|R-S\|_2^2\).

To handle \(X,Y:K\to H\), apply this estimate on \(H\oplus K\) to
\[
 R=\begin{pmatrix}0&X\\X^*&0\end{pmatrix},\qquad
 S=\begin{pmatrix}0&Y\\Y^*&0\end{pmatrix}.
\]
The upper left blocks of \(|R|\) and \(|S|\) give
\[
 \|(XX^*)^{1/2}-(YY^*)^{1/2}\|_2^2
 \le\||R|-|S|\|_2^2\le\|R-S\|_2^2=2\|X-Y\|_2^2 .\qedhere
\]
\end{proof}

\setlength{\abovedisplayskip}{8pt plus 2pt minus 3pt}
\setlength{\belowdisplayskip}{8pt plus 2pt minus 3pt}
\setlength{\belowdisplayshortskip}{5pt plus 2pt minus 2pt}
\section{A norm bound for common preimages}\label{sec:gap}

Recall from \eqref{eq:nu} that
\[
 \nu_D(a)=\left\|\sum_{j=1}^3 a_j\otimes u_j\right\|_{D\otm C^*(\mathbb F_\infty)},
 \qquad \delta=\gapt ,
\]
where the \(u_j\) are the canonical generators. We write \(\nu\)
when \(D=C^*(\mathbb F_\infty)\). Throughout this section,
\(\Tr\) is the ordinary trace, \(\tr_N=N^{-1}\Tr\) on \(M_N\),
and \(\|X\|_2^2=\Tr(X^*X)\) for Hilbert--Schmidt operators.

We seek triples of norm at most \(3-\delta\) whose common
preimages have norm at least \(3\). We first construct triples
in matrix algebras over \(C^*(\mathbb F_\infty)\). A nonamenable
trace gives the upper bound, while the joint moments of the
first two entries will give the lower bound for common preimages.
We then lift the triples to \(C^*(\mathbb F_\infty)\).

\subsection{Separating a trace from almost central vectors}\label{subsec:traces}

For a tracial state \(\sigma\) on \(C^*(\mathbb F_\infty)\), define
the linear functional \(m_\sigma\) on the algebraic tensor product
with the conjugate algebra by
\[
 m_\sigma(a\otimes\ol b)=\sigma(ab^*)\qquad
                 (a,b\in C^*(\mathbb F_\infty)).
\]
Here \(\ol b\) corresponds to \((b^*)^{\mathrm{op}}\) in the opposite
algebra. We use two characterizations of amenability from
Theorem~6.2.7 in~\cite{BO}. First, \(\sigma\) is amenable if and only
if \(m_\sigma\) extends to a state on
\(C^*(\mathbb F_\infty)\otm\ol{C^*(\mathbb F_\infty)}\).
Second, for any faithful representation
\(C^*(\mathbb F_\infty)\subset B(H)\), amenability is equivalent to
the existence of a u.c.p.\ extension
\[
       B(H)\longrightarrow \pi_\sigma(C^*(\mathbb F_\infty))''
\]
of the GNS representation \(\pi_\sigma\).

The first criterion shows that amenable traces form a weak\(^*\)-closed
convex set containing all finite-dimensional traces. Indeed, if
\(\sigma=\tr_N\circ\pi\), then \(m_\sigma\) is the vector state of
\(N^{-1/2}I_N\) in \(\pi\otimes\ol\pi\) by \eqref{eq:hs}.
By Proposition~2.15 in~\cite{Man}, \(C^*(\mathbb F_\infty)\) also
has a nonamenable trace. The Krein--Milman theorem therefore
allows us to fix a nonamenable extreme point \(\tau\) of the
tracial state space.

\begin{lem}\label{lem:trace}
For each \(0<\eps<1\) there exist a positive contraction \(T\) and
unitaries \(v_1,\ldots,v_s\) in \(C^*(\mathbb F_\infty)\) such that
\(\tau(T)>1-\eps\) and
\begin{equation}\label{eq:sep}
 \Tr(h^2\pi(T))\le\eps\|h\|_2^2+
             \frac1s\sum_{i=1}^s\|[\pi(v_i),h]\|_2^2
\end{equation}
for every representation \(\pi:C^*(\mathbb F_\infty)\to B(H)\)
and every \(h\in\HS(H)_+\).
\end{lem}
\begin{proof}
Let \(p\) be the central support of \(\pi_\tau\) in
\(C^*(\mathbb F_\infty)^{**}\). We first show that the left action
of \(p\) annihilates every vector fixed by the diagonal unitaries.
This yields a displacement estimate for \(p\). We then use
compactness to obtain a single positive contraction and a finite
list of unitaries that work for all representations.

\smallskip
\noindent\emph{Separating the traces.}
Identifying states with their normal extensions to the bidual,
we claim that
\begin{equation}\label{eq:disjoint}
 \tau(p)=1,\qquad \sigma(p)=0
          \quad\text{for every amenable trace }\sigma .
\end{equation}
The first equality follows from the definition of \(p\).
For the second, fix an amenable trace \(\sigma\). Since \(\tau\) is extreme,
\(pC^*(\mathbb F_\infty)^{**}\simeq\pi_\tau(C^*(\mathbb F_\infty))''\)
is a finite factor. By uniqueness of the normal tracial state on
this factor, \(\sigma(pa)=c\tau(a)\), where \(c=\sigma(p)\).
In particular, \(c\tau\le\sigma\).

To see that \(c=0\), take \(x=\sum_i a_i\otimes\ol{b_i}\) and
put \(y=\sum_i a_i b_i^*\). For any tracial state \(\lambda\), cyclicity gives
\[
 m_\lambda(x^*x)
 =\sum_{i,j}\lambda(a_i^*a_j b_j^*b_i)=\lambda(y^*y).
\]
Applying Cauchy--Schwarz to \(\tau(y)\) and using the amenability
of \(\sigma\), we obtain
\[
 c|m_\tau(x)|^2\le c\tau(y^*y)\le\sigma(y^*y)
       =m_\sigma(x^*x)\le\|x\|_{\min}^2 .
\]
If \(c>0\), the positive unital functional \(m_\tau\) would extend
to a state on the minimal tensor product, contrary to our choice
of \(\tau\).

\smallskip
\noindent\emph{From invariant vectors to a displacement estimate.}
Let \(\mathcal S\) be the state space of
\(C^*(\mathbb F_\infty)\otm\ol{C^*(\mathbb F_\infty)}\).
For \(\omega\in\mathcal S\) with GNS triple \((\rho,K,\xi)\), write
\(\rho_L(a)=\rho(a\otimes1)\) and extend \(\rho_L\) normally to
the bidual. For each unitary \(v\) put
\[
 W_v=\rho(v\otimes\ol v),\qquad
 D_v(\omega)=\|W_v\xi-\xi\|^2
            =2-2\operatorname{Re}\omega(v\otimes\ol v).
\]
Let \(\eta\) be the unique vector of least norm in the closed
convex hull of \(\{W_v\xi:v\in\U(C^*(\mathbb F_\infty))\}\).
Each \(W_v\) preserves this set and the norm, so uniqueness gives
\(W_v\eta=\eta\).

To show that \(\rho_L(p)\eta=0\), suppose \(\eta\ne0\).
Let \(\varphi\)
be the vector state of \(\eta/\|\eta\|\) and put
\(\sigma(a)=\varphi(a\otimes1)\). For unitary \(b\), invariance
gives \(\rho(1\otimes\ol b)\eta=\rho_L(b^*)\eta\). Using this
identity for \(b\) in the first variable of the inner product
and for \(b^*\) in the second, we obtain
\[
 \sigma(ab^*)=\varphi(a\otimes\ol b)=\sigma(b^*a).
\]
Since unitaries span the algebra, \(\sigma\) is tracial and
\(\varphi\) extends \(m_\sigma\). Hence \(\sigma\) is amenable, and
\eqref{eq:disjoint} gives \(\|\rho_L(p)\eta\|^2=\|\eta\|^2\sigma(p)=0\).
Thus \(\rho_L(p)\eta=0\) in all cases. Since \(\eta\) lies in the
closed convex hull of the orbit, convexity gives
\begin{equation}\label{eq:mass}
 \|\rho_L(p)\xi\|^2=\|\rho_L(p)(\xi-\eta)\|^2
 \le\|\xi-\eta\|^2\le\sup_v D_v(\omega).
\end{equation}

\smallskip
\noindent\emph{Choosing one finite family for all states.}
We approximate \(p\) by positive contractions whose traces already
satisfy the required lower bound. Set
\[
 \mathcal B=\{b\in C^*(\mathbb F_\infty):0\le b\le1,\ \tau(b)>1-\eps\}.
\]
By Kaplansky's density theorem and \(\tau(p)=1\), \(p\) belongs
to the weak\(^*\) closure of \(\mathcal B\). For \(b\in\mathcal B\)
and a unitary \(v\), define \(f_{b,v}(\omega)=\omega(b\otimes1)-D_v(\omega)\).
Approximating \(p\) by elements of \(\mathcal B\) and using
\eqref{eq:mass}, we obtain
\[
 \inf_{b,v} f_{b,v}(\omega)
 \le\|\rho_L(p)\xi\|^2-\sup_vD_v(\omega)\le0
 \qquad(\omega\in\mathcal S).
\]

So far the pair \((b,v)\) may depend on \(\omega\). To obtain
a uniform estimate, note that each \(f_{b,v}\) is weak\(^*\)
continuous and affine. From the open cover \(\{f_{b,v}<\eps\}\)
of \(\mathcal S\) we extract a finite subcover, with corresponding
functions \(f_1,\ldots,f_k\). Thus \(\min_j f_j(\omega)<\eps\)
for all \(\omega\), so the compact convex set
\(\{(f_1(\omega),\ldots,f_k(\omega)):\omega\in\mathcal S\}\)
is disjoint from \([\eps,\infty)^k\). Strict separation gives
\[
 \lambda_j\ge0,\qquad \sum_j\lambda_j=1,\qquad
 \sup_{\omega\in\mathcal S}\sum_j\lambda_j f_j(\omega)<\eps .
\]
Indeed, the separating functional is bounded below on
\([\eps,\infty)^k\), so its coefficients are nonnegative. We
normalize them to sum to one.

Since the inequality is strict and the \(f_j\) are bounded, we
may take all the weights to be rational. Clearing denominators and repeating
the corresponding pairs gives a list \((b_i,v_i)_{i=1}^s\).
By convexity, \(T=s^{-1}\sum_i b_i\) belongs to \(\mathcal B\).
We have therefore obtained
\begin{equation}\label{eq:uniform}
 \tau(T)>1-\eps,\qquad
 \omega(T\otimes1)<\eps+\frac1s\sum_{i=1}^s D_{v_i}(\omega)
                       \quad(\omega\in\mathcal S).
\end{equation}

\Needspace{11\baselineskip}
\smallskip
\noindent\emph{Passing to Hilbert--Schmidt operators.}
Fix a representation \(\pi\) as in the lemma. For
\(0\ne h\in\HS(H)_+\), let \(\omega_h\) be the vector state of
\(h/\|h\|_2\) in \(\pi\otimes\ol\pi\). By \eqref{eq:hs},
\[
 \begin{aligned}
 \|h\|_2^2\,\omega_h(T\otimes1)&=\Tr(h^2\pi(T)),\\
 \|h\|_2^2\,D_v(\omega_h)
     &=\|\pi(v)h\pi(v)^*-h\|_2^2=\|[\pi(v),h]\|_2^2 .
 \end{aligned}
\]
Substituting into \eqref{eq:uniform} and multiplying by
\(\|h\|_2^2\), we obtain
\[
 \Tr(h^2\pi(T))\le\eps\|h\|_2^2+
             \frac1s\sum_{i=1}^s\|[\pi(v_i),h]\|_2^2 .
\]
Both sides vanish for \(h=0\).
\end{proof}

\subsection{A commutator estimate and vanishing moments}

Fix \(v_1,\ldots,v_s\) as in Lemma~\ref{lem:trace} and put \(d=2s\).
We combine the \(s\) commutators in \eqref{eq:sep} into a single
commutator using the self-adjoint unitary
\[
 R=\bigoplus_{i=1}^s
      \begin{pmatrix}0&v_i\\v_i^*&0\end{pmatrix}
       \in M_d(C^*(\mathbb F_\infty)).
\]
For odd \(m\), set \(N=md\) and define
\begin{equation}\label{eq:unitaries}
 Z_m=\diag(e^{2\pi i k/m})_{k=0}^{m-1},\qquad
 V_m=Z_m\otimes R,\qquad Q_m=Z_m^2\otimes I_d .
\end{equation}
Since \(R^2=I_d\otimes1\), the square \(V_m^2=Q_m\otimes1\)
has scalar entries.

Fix a representation of \(C^*(\mathbb F_\infty)\) on \(H\) and
use the same notation for the images of the matrix entries.
For \(h\in\HS(H)\), put \(J_N(h)=N^{-1/2}I_N\otimes h\).
Summing the squared Hilbert--Schmidt norms of the blocks gives
\begin{equation}\label{eq:energy}
 \begin{aligned}
 \|[V_m,J_N(h)]\|_2^2
 &=\frac{m}{N}\sum_{i=1}^s
          \bigl(\|[v_i,h]\|_2^2+\|[v_i^*,h]\|_2^2\bigr)\\
 &=\frac1s\sum_{i=1}^s\|[v_i,h]\|_2^2,
 \end{aligned}
\end{equation}
where we used \([v_i^*,h]=-v_i^*[v_i,h]v_i^*\).

We now choose a second unitary \(U_m\). The commutator estimate
below will let us approximate operators that almost commute with
\(U_m\) and \(V_m^2\) by operators of the form \(J_N(h)\).
The moment limit will identify the trace used in
Theorem~\ref{thm:gap}.

\Needspace{12\baselineskip}
\begin{lem}\label{lem:pair}
For fixed \(R\) there are unitaries \(A_m\in M_N\) such that,
for all sufficiently large odd \(m\) and all \(X\in M_N\),
\begin{equation}\label{eq:sg}
 \|X-\tr_N(X)I_N\|_2
 \le 2\bigl(\|[A_m,X]\|_2^2+\|[Q_m,X]\|_2^2\bigr)^{1/2}.
\end{equation}
Moreover, with \(U_m=A_m\otimes1\) and
\(\tau_N=\tr_N\otimes\tau\), every nonempty reduced word \(w\)
in two free generators satisfies
\begin{equation}\label{eq:word}
                  \lim_{\substack{m\to\infty\\m\ \mathrm{odd}}}
                  \tau_N(w(U_m,V_m))=0 .
\end{equation}
\end{lem}

\begin{proof}
Keep \(d\) fixed and let \(m\) tend to infinity through odd integers.
We transfer a commutator estimate for two independent Haar
unitaries to a pair whose second member is \(Q_m\). The first
member remains Haar distributed, so we can use asymptotic
freeness to compute the limiting moments.

\smallskip
\noindent\emph{Matching the spectra.}
For each \(m\), let \(A'_m,B'_m\in M_N\) be independent Haar
unitaries, and take the pairs independent for distinct \(m\).
By Corollary~4.7 in~\cite{FJP} with two generators, almost surely
for all sufficiently large \(m\) we have
\begin{equation}\label{eq:haar}
 \|X\|_2^2\le2\bigl(\|[A'_m,X]\|_2^2+\|[B'_m,X]\|_2^2\bigr)
               \qquad(\tr_N(X)=0).
\end{equation}
Using \(\Tr\) instead of \(\tr_N\) multiplies both sides by \(N\).

Write the eigenvalues of \(B'_m\) as \(e^{2\pi i\alpha_j}\),
where \(0\le\alpha_1\le\cdots\le\alpha_N<1\). The uniform convergence of the
quantiles of the eigenangles (Section~3.4 in~\cite{CM}) gives
\[
            \Delta_m=\max_{1\le j\le N}|\alpha_j-j/N|
                       \longrightarrow0\quad\text{almost surely}.
\]
By Fubini's theorem, we may fix \((B'_m)\) so that
\(\Delta_m\to0\) and, for almost every \((A'_m)\),
\eqref{eq:haar} holds for all sufficiently large \(m\).

Since \(m\) is odd, squaring permutes the \(m\)-th roots of unity.
Each root occurs with multiplicity \(d\) in \(Q_m\).
Thus the eigenvalues \(e^{2\pi i\beta_j}\) of \(Q_m\), ordered by
increasing argument in \([0,2\pi)\), satisfy
\[
 \beta_j=\frac1m\left\lfloor\frac{j-1}{d}\right\rfloor,\qquad
 \max_j|\beta_j-j/N|\le\frac1m .
\]
Choose \(W_m\) unitary so that \(B_m=W_mB'_mW_m^*\) is diagonal,
with \(e^{2\pi i\alpha_j}\) in the position of \(e^{2\pi i\beta_j}\)
in \(Q_m\). This matching gives
\[
 \gamma_m=\|B_m-Q_m\|
  =\max_j |e^{2\pi i\alpha_j}-e^{2\pi i\beta_j}|
  \le2\pi(\Delta_m+1/m)\longrightarrow0 .
\]
Since the \(W_m\) are now deterministic, the unitaries
\(A_m=W_mA'_mW_m^*\) are still independent and Haar distributed.

\smallskip
\noindent\emph{Transferring the commutator estimate.}
Put \(X_0=X-\tr_N(X)I_N\). Subtracting the scalar part leaves
commutators unchanged. The reverse triangle inequality in the
Hilbert direct sum and \eqref{eq:haar} applied to \(W_m^*X_0W_m\)
give
\[
 \begin{aligned}
 &\bigl(\|[A_m,X]\|_2^2+\|[Q_m,X]\|_2^2\bigr)^{1/2}\\
 &\quad\ge
 \bigl(\|[A_m,X_0]\|_2^2+\|[B_m,X_0]\|_2^2\bigr)^{1/2}
                 -\|[Q_m-B_m,X_0]\|_2\\
 &\quad\ge (1/\sqrt2-2\gamma_m)\|X_0\|_2 .
 \end{aligned}
\]
Here we used \(\|[Q_m-B_m,X_0]\|_2\le2\gamma_m\|X_0\|_2\).
Since \(1/\sqrt2-2\gamma_m>1/2\) for large \(m\), this proves
\eqref{eq:sg}.

\smallskip
\noindent\emph{Computing the limiting moments.}
To apply Theorem~1.4 in~\cite{CM}, we first verify strong
convergence in distribution of the deterministic family
\[
 \mathcal Y_m=\bigl(Z_m\otimes I_d,(I_m\otimes e_{ij})_{i,j=1}^d\bigr).
\]
Here the \(e_{ij}\) are the standard matrix units in \(M_d\).
For a \(*\)-polynomial \(P\), put \(P_z=P(zI_d,(e_{ij})_{i,j=1}^d)\).
Let \(\mu\) be Haar probability measure on \(\mathbb T\). The
block diagonal form of \(P(\mathcal Y_m)\) gives
\[
 \begin{aligned}
 \tr_N(P(\mathcal Y_m))
   &=\frac1m\sum_{z^m=1}\tr_d(P_z)
      \longrightarrow\int_{\mathbb T}\tr_d(P_z)\,d\mu(z),\\
 \|P(\mathcal Y_m)\|&=\max_{z^m=1}\|P_z\|
      \longrightarrow\max_{z\in\mathbb T}\|P_z\|.
 \end{aligned}
\]
Thus the limit is \(\mathcal Y=(zI_d,(e_{ij})_{i,j=1}^d)\) in
\(C(\mathbb T,M_d)\). The theorem gives almost sure convergence of
\((A_m,\mathcal Y_m)\) in \(*\)-moments to \((a,\mathcal Y)\),
where \(a\) is a Haar unitary free from \(C(\mathbb T,M_d)\).

To apply freeness, fix \(\ell\ne0\). In the expansion of
\(V_m^\ell\), the matrices \(Z_m^\ell\otimes e_{ij}\) have
trace zero for all sufficiently large \(m\). Indeed,
\[
 V_m^\ell=\sum_{i,j=1}^d (Z_m^\ell\otimes e_{ij})\otimes(R^\ell)_{ij},
 \qquad
 \tr_N(Z_m^\ell\otimes e_{ij})
   =\tr_d(e_{ij})\,\frac1m\sum_{z^m=1}z^\ell=0
\]
once \(m>|\ell|\). Likewise \(\tr_N(A_m^k)\to0\) for \(k\ne0\).

Write a reduced word involving the second generator as
\[
 w=g^{k_0}h^{\ell_1}g^{k_1}\cdots h^{\ell_r}g^{k_r},
 \qquad \ell_t\ne0\ (1\le t\le r),\qquad k_t\ne0\ (0<t<r).
\]
The endpoint exponents may vanish. Expanding the powers of \(V_m\)
expresses \(\tau_N(w(U_m,V_m))\) as a sum of \(d^{2r}\) terms of the form
\[
 \tr_N\!\left(A_m^{k_0}
         \prod_{t=1}^r\bigl[(Z_m^{\ell_t}\otimes e_{i_tj_t})A_m^{k_t}\bigr]
        \right)
 \ \tau\!\left(\prod_{t=1}^r (R^{\ell_t})_{i_tj_t}\right).
\]
Omit any identity factors at the endpoints. The first trace
then converges to the trace of an alternating product of centered
elements from two free algebras. That trace is zero by freeness.
The second factor is independent of \(m\), and the number of terms
is fixed. This proves \eqref{eq:word} for words involving \(h\).
For \(w=g^k\), the assertion follows from \(\tr_N(A_m^k)\to0\).

Since the nonempty reduced words form a countable set, we can
choose a single realization satisfying both assertions.
\end{proof}

\subsection{The uniform upper bound}

\begin{lem}\label{lem:bound}
Take \(0<\eps\le1/10\), and let \(T,v_1,\ldots,v_s\) be as in
Lemma~\ref{lem:trace}. With the notation of Lemma~\ref{lem:pair},
for all sufficiently large odd \(m\) we have
\[
             \nu_{M_N(C^*(\mathbb F_\infty))}(U_m,V_m,I_N\otimes T)\le3-\delta .
\]
\end{lem}
\begin{proof}
Fix \(m\) for which \eqref{eq:sg} holds and write
\[
 a=(U,V,T_0)=(U_m,V_m,I_N\otimes T).
\]
Suppose that \(\nu_{M_N(C^*(\mathbb F_\infty))}(a)>3-\delta\).
We will derive incompatible bounds on \(\|T_0X\|_2\) by testing
the sum on a suitable unit vector \(X\) in a Hilbert--Schmidt space.

\smallskip
\noindent\emph{From near equality to small commutators.}
Compute the minimal tensor norm using faithful representations
of \(C^*(\mathbb F_\infty)\) on \(H\) and \(\ol K\), amplifying
the first to \(M_N(C^*(\mathbb F_\infty))\). Write \(\ol{Y_j}\)
for the image of \(u_j\) on \(\ol K\). By \eqref{eq:hs}, we can
choose \(X\in\HS(K,\mathbb C^N\otimes H)\) of norm one such that \(\|\sum_j a_jXY_j^*\|_2>3-\delta\).
Right multiplication by \(Y_3\) preserves the norm and removes
the right unitary from the third term. Thus, with \(X_j=a_jXY_j^*Y_3\),
\[
 X_3=T_0X,\qquad \Big\|\sum_{j=1}^3 X_j\Big\|_2>3-\delta .
\]

To quantify how close the three vectors are, expand the squares
and use \(\|X_1\|_2=\|X_2\|_2=1\) and \(\|X_3\|_2\le1\). This gives
\[
 \sum_{i<j}\|X_i-X_j\|_2^2+3(1-\|X_3\|_2^2)
   =9-\Big\|\sum_{j=1}^3 X_j\Big\|_2^2<6\delta .
\]
In particular, \(\|X_j-X_3\|_2<\sqrt{6\delta}\) for \(j=1,2\).
To compare \(X_3\) with \(X\), use \((I-T_0)^2\le I-T_0^2\),
which follows from \(0\le T_0\le I\). We obtain
\[
 \|X-X_3\|_2^2=\|(I-T_0)X\|_2^2\le1-\|X_3\|_2^2<2\delta .
\]

Set \(S=(XX^*)^{1/2}\). The right unitaries cancel in \(X_jX_j^*\),
so \((X_jX_j^*)^{1/2}=a_jSa_j^*\) for \(j=1,2\).
Applying Lemma~\ref{lem:absolute} to \(X_j\) and \(X\) gives
\begin{equation}\label{eq:near}
 \begin{aligned}
 \|[a_j,S]\|_2
 &=\|a_jSa_j^*-S\|_2\le\sqrt2\,\|X_j-X\|_2\\
 &\le\sqrt2\bigl(\|X_j-X_3\|_2+\|X_3-X\|_2\bigr)
   <6\sqrt\delta=:b .
 \end{aligned}
\end{equation}

\smallskip
\noindent\emph{Removing the matrix factor.}
Lemma~\ref{lem:trace} requires a positive Hilbert--Schmidt operator
on \(H\). We obtain one by projecting \(S\) orthogonally onto
\(I_N\otimes\HS(H)\). The projected vector is
\[
 S_0=I_N\otimes(\tr_N\otimes\id)(S)=J_N(h),\qquad
 h=\sqrt N\,(\tr_N\otimes\id)(S).
\]
Thus \(h\ge0\) and \(\|h\|_2=\|S_0\|_2\le\|S\|_2=1\).

To estimate the error, write
\(S=\sum_\lambda S_\lambda\otimes e_\lambda\) with
\(S_\lambda\in M_N\) and \((e_\lambda)\) an orthonormal basis of
\(\HS(H)\). Since \(U=A_m\otimes I_H\) and \(V^2=Q_m\otimes I_H\),
we can apply \eqref{eq:sg} to each \(S_\lambda\) and sum by
Parseval's identity to obtain
\[
 \begin{aligned}
 \|S-S_0\|_2^2
 &=\sum_\lambda\|S_\lambda-\tr_N(S_\lambda)I_N\|_2^2\\
 &\le4\bigl(\|[U,S]\|_2^2+\|[V^2,S]\|_2^2\bigr)
 \le 20b^2 .
 \end{aligned}
\]
The last step uses \eqref{eq:near} and
\([V^2,S]=V[V,S]+[V,S]V\). Hence
\[
 \|S-S_0\|_2<5b,\qquad
 \|[V,S_0]\|_2\le\|[V,S]\|_2+2\|S-S_0\|_2<11b .
\]

\smallskip
\noindent\emph{Comparing the bounds on \(\|T_0X\|_2\).}
First estimate \(\|T_0S_0\|_2\). Since \(T_0^2\le T_0\)
and \(S_0=J_N(h)\), \eqref{eq:sep} and \eqref{eq:energy} give
\[
 \|T_0S_0\|_2^2\le\Tr(S_0^2T_0)=\Tr(h^2T)
 \le\eps\|h\|_2^2+\|[V,S_0]\|_2^2\le\eps+121b^2 .
\]
Now \(\|T_0X\|_2=\|T_0S\|_2\) because \(XX^*=S^2\).
On the other hand, \(\|\sum_j X_j\|_2>3-\delta\) and
\(\|X_1\|_2=\|X_2\|_2=1\) force \(\|X_3\|_2>1-\delta\). Hence
\[
 1-\delta<\|X_3\|_2=\|T_0S\|_2
 \le\|T_0S_0\|_2+\|S-S_0\|_2
 <\sqrt{\eps+121b^2}+5b .
\]
For \(\eps\le1/10\) and \(b=6\sqrt\delta=0.006\), the right-hand
side is less than \(1/2\), a contradiction.
\end{proof}

\subsection{The common preimage theorem}

We now lift the matrix triples to \(C^*(\mathbb F_\infty)\).
The uniform upper bound survives the lifting, while the moment
conditions give a lower bound for every common preimage.

\begin{thm}\label{thm:gap}
There is a sequence of triples \(x^{(n)}\) in \(C^*(\mathbb F_\infty)\)
such that
\[
 \sup_n\nu(x^{(n)})\le3-\delta,\qquad
 \nu(z)\ge3\quad\text{for every common preimage }z .
\]
A triple \(z\) in \(C^*(\mathbb F_\infty)\) is a common preimage if
for each \(n\) there is a unital endomorphism \(\theta_n\) of
\(C^*(\mathbb F_\infty)\) with \(\theta_n(z_j)=x_j^{(n)}\) for \(j=1,2,3\).
\end{thm}

\begin{proof}
\emph{Choosing the triples.}
Fix \(n\ge1\) and apply Lemma~\ref{lem:trace} with
\(\eps_n=1/(10n)\). Keep the resulting \(T_n\) and \(s_n\)
unitaries fixed as \(m\) varies. There are only finitely many
nonempty reduced words of length at most \(n\). By
Lemmas~\ref{lem:pair} and~\ref{lem:bound}, we can therefore choose
one odd \(m_n\) large enough to satisfy all the moment and norm
bounds in \eqref{eq:choice} below. Put
\[
 N_n=2s_nm_n,\qquad D_n=M_{N_n}(C^*(\mathbb F_\infty)),\qquad
 \tau_n=\tr_{N_n}\otimes\tau .
\]
Writing \(U_n,V_n\) for the chosen unitaries in \(D_n\), we have
\begin{equation}\label{eq:choice}
 \begin{aligned}
 a^{(n)}&=(U_n,V_n,I_{N_n}\otimes T_n),&
 \nu_{D_n}(a^{(n)})&\le3-\delta,\\
 |\tau_n(w(U_n,V_n))|&<1/n\quad(1\le |w|\le n),&
 \tau_n(a_3^{(n)})&>1-\eps_n .
 \end{aligned}
\end{equation}

\Needspace{7\baselineskip}
Since \(D_n\) is generated by countably many unitaries, there is
a surjection \(q_n:C^*(\mathbb F_\infty)\to D_n\). By Lemma~3.3
in~\cite{K94} and Lemma~\ref{lem:matrix}, \(D_n\) has the LP.
Lifting its identity map gives a c.c.p.\ section \(\psi_n\) of \(q_n\).
Set \(x_j^{(n)}=\psi_n(a_j^{(n)})\). Complete contractivity of
\(\psi_n\) gives
\[
 \nu(x^{(n)})\le\nu_{D_n}(a^{(n)})\le3-\delta .
\]

\smallskip
\noindent\emph{Passing to a limiting trace.}
Let \(z\) be a common preimage with endomorphisms \(\theta_n\).
The maps \(\phi_n=q_n\circ\theta_n\) recover the original triples since
\[
 \phi_n(z_j)=q_n(x_j^{(n)})=q_n\psi_n(a_j^{(n)})=a_j^{(n)} .
\]
By separability, we may pass to a subsequence along which
\(\tau_n\circ\phi_n\to\rho\) weak\(^*\). All subsequent limits
are taken along this subsequence. Put \(M=\pi_\rho(C^*(\mathbb F_\infty))''\)
and \(b_j=\pi_\rho(z_j)\). The faithful normal trace \(\widehat\rho\)
induced by \(\rho\) on \(M\) satisfies, for every \(*\)-polynomial \(f\),
\[
 \widehat\rho(f(b_1,b_2,b_3))
 =\rho(f(z_1,z_2,z_3))=\lim_n\tau_n(f(a^{(n)})).
\]

For \(j=1,2\), the unitarity of \(a_j^{(n)}\) implies
\(\widehat\rho((b_j^*b_j-1)^2)=\widehat\rho((b_jb_j^*-1)^2)=0\).
For the third entry, \(0\le a_3^{(n)}\le1\) and \eqref{eq:choice} give
\[
 \widehat\rho((1-b_3)^*(1-b_3))
 =\lim_n\tau_n((1-a_3^{(n)})^2)
 \le\lim_n(1-\tau_n(a_3^{(n)}))=0 .
\]
By faithfulness, \(b_1,b_2\) are unitaries and \(b_3=1\).
Moreover, for each nonempty reduced word \(w\), \eqref{eq:choice}
applies once \(n\ge|w|\), so
\[
 \widehat\rho(w(b_1,b_2))=\lim_n\tau_n(w(U_n,V_n))=0 .
\]

\smallskip
\noindent\emph{An amenable trace from the same matrices.}
To represent the second tensor factor by right multiplication,
put \(P=W^*(b_1,b_2)\subset M\) and define
\[
 \beta:C^*(\mathbb F_\infty)\longrightarrow P^{\mathrm{op}},
 \qquad \beta(u_1)=(b_1^*)^{\mathrm{op}},\quad
 \beta(u_2)=(b_2^*)^{\mathrm{op}},\quad
 \beta(u_j)=1\ \ (j\ge3).
\]
We prove that \(\sigma=\widehat\rho^{\,\mathrm{op}}\circ\beta\)
is amenable on \(C^*(\mathbb F_\infty)\). The point of squaring
\(V_n\) is that \(U_n\) and \(V_n^2\) both lie in \(M_{N_n}\otimes1\).
Identifying this subalgebra with \(M_{N_n}\), define
\[
 \gamma_n:C^*(\mathbb F_\infty)\longrightarrow M_{N_n},\qquad
 \gamma_n(u_1)=U_n,\quad\gamma_n(u_2)=V_n^2,\quad
 \gamma_n(u_j)=I_{N_n}\ \ (j\ge3).
\]

For \(g\in\mathbb F_\infty\), let \(u_g\) be its canonical unitary
and let \(w\) be the reduced word obtained by sending all generators
after the first two to the identity. Since \(\beta(u_g)=(w(b_1,b_2)^*)^{\mathrm{op}}\),
\[
 \sigma(u_g)=\overline{\widehat\rho(w(b_1,b_2))}
             =\mathbf1_{\{w=e\}},\qquad
 \tr_{N_n}(\gamma_n(u_g))=\tau_n(w(U_n,V_n^2)).
\]
If \(w=e\), both traces equal one. Otherwise, replacing the second
generator by its square doubles its exponents without introducing
cancellations. The resulting reduced word is nonempty and has
length at most \(2|w|\), so \eqref{eq:choice} gives
\[
 |\tau_n(w(U_n,V_n^2))|<1/n\qquad(n\ge2|w|).
\]
Thus \(\tr_{N_n}\circ\gamma_n\to\sigma\) weak\(^*\) by density of
the group algebra. The weak\(^*\) closedness of the amenable
traces established in Section~\ref{subsec:traces} proves the claim.

\Needspace{5\baselineskip}
\smallskip
\noindent\emph{Extending \(\beta\).}
Represent \(C^*(\mathbb F_\infty)\) faithfully on \(\ell_2\).
Since \(\beta\) has weakly dense range and the trace on
\(P^{\mathrm{op}}\) is faithful and normal, we may identify the
GNS von Neumann algebra of \(\sigma\) with \(P^{\mathrm{op}}\).
Under this identification \(\pi_\sigma\) corresponds to \(\beta\).
Theorem~6.2.7 in~\cite{BO} now gives a u.c.p.\ extension
\(\widetilde\beta:B(\ell_2)\to P^{\mathrm{op}}\).

\Needspace{15\baselineskip}
\smallskip
\noindent\emph{Estimating the norm of \(z\).}
Embedding the second factor in \(B(\ell_2)\) preserves the minimal
norm. By the LLP of \(C^*(\mathbb F_\infty)\) and \eqref{eq:kir}, this
norm now equals the maximal norm, for which \(\pi_\rho\otimes\widetilde\beta\)
is contractive. Since \(b_3=1\), we have
\(\widetilde\beta(u_j)=(b_j^*)^{\mathrm{op}}\) for \(j=1,2,3\).

On \(L^2(M,\widehat\rho)\), the commuting left and right actions
\(L\) of \(M\) and \(R\) of \(P\) define a representation of
\(M\otM P^{\mathrm{op}}\). Each \(L_{b_j}R_{b_j^*}\) fixes the
unit vector \(\widehat 1\). Evaluating on this vector gives
\begin{align*}
 \nu(z)
 &=\left\|\sum_{j=1}^3 z_j\otimes u_j\right\|_{C^*(\mathbb F_\infty)\otM B(\ell_2)}\\
 &\ge\left\|\sum_{j=1}^3 b_j\otimes (b_j^*)^{\mathrm{op}}\right\|_{M\otM P^{\mathrm{op}}}\\
 &\ge\left\|\sum_{j=1}^3 L_{b_j}R_{b_j^*}\widehat 1\right\|_2
   =\|3\widehat 1\|_2=3 .\qedhere
\end{align*}
\end{proof}

\Needspace{20\baselineskip}
\section{Local lifting without global lifting}\label{sec:main}

For the canonical generators \(u_j\) of \(C^*(\mathbb F_\infty)\), put
\[
 E_n=\spn\{u_1,\ldots,u_n\},\qquad E=E_3,\qquad
 \delta=\gapt,\qquad c=3-\delta .
\]
Recall that \(\nu(z)\) is the minimal tensor norm of
\(\sum_{j=1}^3 z_j\otimes u_j\) and \(\dcb\) denotes the completely
bounded Banach--Mazur distance. We apply Theorem~\ref{thm:gap} first
to controllable spaces and then, via the resulting distance bound,
to the algebra \(\AP\) of Lemma~\ref{lem:cone}.

\begin{thm}\label{thm:distance}
For every three-dimensional controllable operator space \(F\),
\[
                   \dcb(E,F)\ge\frac{3}{3-\delta}.
\]
In particular, this estimate holds for every three-dimensional
subspace of a separable \(C^*\)-algebra with the WEP and the LP.
For \(n\ge1\), the space \(\MAX(\ell_1^n)\) is controllable exactly
when \(n\le2\).
\end{thm}

\begin{proof}
\emph{The distance bound.}
Let \(v:E\to F\) be an isomorphism. Rescaling \(v\), we may
assume \(\|v\|_{\cb}=1\) without changing its distortion. For the triples \(x^{(n)}\) of Theorem~\ref{thm:gap},
complete contractivity of \(v\) gives
\[
  y_n=\frac1c\sum_{j=1}^3 x_j^{(n)}\otimes v(u_j)
              \in \mathrm{Ball}(C^*(\mathbb F_\infty)\otm F).
\]
Since \(F\) is controllable, a single tensor \(t\) of norm at most
one has all the \(y_n\) in its orbit. Expanding \(t\) in the
basis \((v(u_j))_{j=1}^3\) of \(F\), we obtain
\[
 t=\sum_{j=1}^3 t_j\otimes v(u_j),\qquad
                 (\theta_n\otimes\id_F)t=y_n ,
\]
where each \(\theta_n\) is a unital endomorphism of \(C^*(\mathbb F_\infty)\).
Comparing coefficients gives \(\theta_n(ct_j)=x_j^{(n)}\).
Thus \(z=(ct_1,ct_2,ct_3)\) is a common preimage. By
Theorem~\ref{thm:gap},
\[
 3\le\nu(z)=c\|(\id\otimes v^{-1})t\|
       \le c\|v^{-1}\|_{\cb}
       =c\|v\|_{\cb}\|v^{-1}\|_{\cb}.
\]
Taking the infimum over \(v\) proves the distance bound.
Proposition~\ref{prop:P} gives the assertion for subspaces of
separable algebras with the WEP and the LP.

\Needspace{12\baselineskip}
\smallskip
\noindent\emph{Identifying the span of the generators.}
Let \((e_j)_{j=1}^n\) be the standard basis of \(\ell_1^n\).
By the definition of the maximal operator space structure, for
\(b_1,\ldots,b_n\in M_k\) we have
\[
 \left\|\sum_j b_j\otimes e_j\right\|_{M_k(\MAX(\ell_1^n))}
 =\sup_{\|T_j\|\le1}\left\|\sum_j b_j\otimes T_j\right\|
 =\left\|\sum_j b_j\otimes u_j\right\|_{M_k(C^*(\mathbb F_\infty))} .
\]
The supremum runs over contractions \(T_j\) on a common Hilbert
space \(H\) of arbitrary dimension. For the second equality, let
\(W_j\) be the unitary on \(H\oplus H\) given by
\[
 \begin{pmatrix}
 T_j &(I-T_jT_j^*)^{1/2}\\
 (I-T_j^*T_j)^{1/2}&-T_j^*
 \end{pmatrix}
\]
so that \(\sum_j b_j\otimes T_j\) is a compression of
\(\sum_j b_j\otimes W_j\). By universality, the latter has norm
at most \(\|\sum_j b_j\otimes u_j\|\). The reverse inequality follows
because unitaries are contractions. Thus \(e_j\mapsto u_j\) is a
complete isometry from \(\MAX(\ell_1^n)\) onto \(E_n\).

\smallskip
\Needspace{18\baselineskip}
\noindent\emph{Determining the controllable cases.}
It suffices to treat \(E_n\). Indeed, for any surjective complete
isometry \(w\), the map \(\id\otimes w\) carries one unit ball onto
the other and intertwines the endomorphisms acting on the first
factor. It therefore carries controlling tensors to controlling tensors.

Since \(\dcb(E,E)=1<3/c\), the distance bound rules out
controllability of \(E_3\). For \(n>3\), the automorphism \(\alpha\) of \(C^*(\mathbb F_\infty)\) that negates \(u_4,\ldots,u_n\)
and fixes the other generators gives a completely contractive
projection \(R=(\id+\alpha)|_{E_n}/2:E_n\to E_3\).
Suppose \(t\) controls \(E_n\). By injectivity of the minimal
tensor product, each \(y\) in the unit ball of
\(C^*(\mathbb F_\infty)\otm E_3\) also belongs to the unit ball for
\(E_n\). Hence \(y=(\theta\otimes\id)t\) for some unital endomorphism
\(\theta\). Applying \(\id\otimes R\) gives
\[
 y=(\id\otimes R)y
   =(\theta\otimes\id_{E_3})(\id\otimes R)t,\qquad
 \|(\id\otimes R)t\|\le1 .
\]
Thus \((\id\otimes R)t\) would control \(E_3\), a contradiction.

Finally, left multiplication by \(u_1^*\) is a complete isometry,
and
\[
           u_1^*E_1=\mathbb C1,\qquad
           u_1^*E_2=\spn\{1,u_1^*u_2\}\subset C^*(u_1^*u_2).
\]
The algebra on the right is separable and abelian, hence nuclear.
It has the WEP by \eqref{eq:kir} and the LP by Theorem~3.10
in~\cite{CE}. By Proposition~\ref{prop:P}, both subspaces are
controllable, and hence so are \(E_1\) and \(E_2\).
\end{proof}

\Needspace{14\baselineskip}
We now apply the uniform bound in Theorem~\ref{thm:distance} to
the algebra \(\AP\) of Lemma~\ref{lem:cone}.

\begin{thm}\label{thm:main}
The separable unital \(C^*\)-algebra \(\AP\) obtained from
Pisier's construction in Lemma~\ref{lem:cone} has the WEP and
the LLP but fails the LP. Thus Kirchberg's conjecture~D is false.
\end{thm}
\begin{proof}
By Lemma~\ref{lem:cone}, \(\AP\) has the WEP and the LLP.
If it also had the LP, Proposition~\ref{prop:P} would make every
three-dimensional subspace \(F\subset\AP\) controllable.
Combining \eqref{eq:cone} with Theorem~\ref{thm:distance} would then give
\[
 1=\inf_{\substack{F\subset\AP\\ \dim F=3}}\dcb(E,F)
       \ge\frac{3}{3-\delta}>1 .
\]
Hence \(\AP\) fails the LP.
\end{proof}

\medskip
\noindent\textbf{\textit{AI Use Statement.}}
We used OpenAI's ChatGPT to explore mathematical arguments and
revise the exposition, particularly in Section~\ref{sec:gap}.
The authors take responsibility for the content and correctness of
the manuscript.

\begingroup
\small
\phantomsection
\pdfbookmark[1]{References}{refs}

\endgroup

\bigskip
\noindent
\begin{minipage}[t]{0.51\linewidth}
\small
\textsc{Zhe Dong}\\
School of Mathematical Sciences\\
Zhejiang University\\
Hangzhou 310027, China\\
\textit{E-mail address:} \href{mailto:dongzhe@zju.edu.cn}{\texttt{dongzhe@zju.edu.cn}}
\end{minipage}\hfill
\begin{minipage}[t]{0.47\linewidth}
\small
\textsc{Jicheng Tao}\\
Department of Mathematics\\
China Jiliang University\\
Hangzhou 310018, China\\
\textit{E-mail address:} \href{mailto:taojc@cjlu.edu.cn}{\texttt{taojc@cjlu.edu.cn}}
\end{minipage}

\begin{thebibliography}{99}
\setlength{\itemsep}{2.5pt plus 0.5pt minus 0.5pt}
\setlength{\parskip}{0pt}

\bibitem{Boca}
F.-P. Boca, A note on full free product \(C^*\)-algebras, lifting
and quasidiagonality, in \emph{Operator Theory, Operator Algebras and
Related Topics} (Timi\c{s}oara, 1996), Theta Foundation, Bucharest,
1997, 51--63.

\bibitem{BO}
N. P. Brown and N. Ozawa, \emph{\(C^*\)-Algebras and
Finite-Dimensional Approximations}, Graduate Studies in Mathematics
\textbf{88}, American Mathematical Society, Providence, RI, 2008.

\bibitem{CE}
M.-D. Choi and E. G. Effros, The completely positive lifting problem
for \(C^*\)-algebras, \emph{Ann. of Math.} (2) \textbf{104} (1976),
585--609.

\bibitem{CM}
B. Collins and C. Male, \href{https://doi.org/10.24033/asens.2211}{The strong asymptotic freeness of Haar and deterministic matrices},
\emph{Ann. Sci. \'Ec. Norm. Sup\'er.} (4) \textbf{47} (2014), 147--163.

\bibitem{Connes}
A. Connes, Classification of injective factors. Cases
\(\mathrm{II}_1,\ \mathrm{II}_\infty,\ \mathrm{III}_\lambda,\ \lambda\ne1\),
\emph{Ann. of Math.} (2) \textbf{104} (1976), 73--115.

\bibitem{EH}
E. G. Effros and U. Haagerup, Lifting problems and local
reflexivity for \(C^*\)-algebras, \emph{Duke Math. J.} \textbf{52}
(1985), 103--128.

\bibitem{ES}
D. Enders and T. Shulman, On the (local) lifting property,
\arx{2403.12224v4}, 2026.

\bibitem{FJP}
I. Farah, D. Jekel and J. Pi, \href{https://doi.org/10.1017/jsl.2025.10100}{Quantum expanders and quantifier reduction for tracial von Neumann algebras},
\emph{J. Symb. Log.} \textbf{91} (2026), 776--812.

\bibitem{G}
M. Gould, Uncountable abelian group \(C^*\)-algebras fail the
lifting property, \arx{2607.20407}, 2026.

\bibitem{I}
A. Ioana, Failure of the local lifting property for
\(C^*(\mathbb{F}_2\times\mathbb{F}_2)\), \arx{2611.36797}, 2026.

\bibitem{ISW}
A. Ioana, P. Spaas and M. Wiersma, Cohomological obstructions to
lifting properties for full \(C^*\)-algebras of property (T) groups,
\emph{Geom. Funct. Anal.} \textbf{30} (2020), 1402--1438.

\bibitem{JNVWY}
Z. Ji, A. Natarajan, T. Vidick, J. Wright and H. Yuen,
\(\mathrm{MIP}^*=\mathrm{RE}\), \arx{2001.04383v4}, 2026,
to appear in \emph{Ann. of Math.}

\bibitem{K}
E. Kirchberg, On nonsemisplit extensions, tensor products and
exactness of group \(C^*\)-algebras, \emph{Invent. Math.}
\textbf{112} (1993), 449--489.

\bibitem{K94}
E. Kirchberg, \href{https://doi.org/10.1515/crll.1994.452.39}{Commutants of unitaries in UHF algebras and functorial properties of exactness},
\emph{J. Reine Angew. Math.} \textbf{452} (1994), 39--77.

\bibitem{Man}
A. Manzoor, \href{https://doi.org/10.1017/S0010437X26103431}{There is an equivalence relation whose von Neumann algebra is not Connes embeddable},
\emph{Compos. Math.} \textbf{162} (2026), 1851--1868.

\bibitem{PN}
G. Pisier, A non-nuclear \(C^*\)-algebra with the weak expectation
property and the local lifting property, \emph{Invent. Math.}
\textbf{222} (2020), 513--544.

\bibitem{PT}
G. Pisier, On the lifting property for \(C^*\)-algebras,
\emph{J. Noncommut. Geom.} \textbf{16} (2022), 967--1006.

\bibitem{PL}
G. Pisier, The lifting property for \(C^*\)-algebras: From local
to global?, \href{https://www.uni-muenster.de/FB10/mjm/acc/mjm-Pisier.pdf}{\emph{M\"unster J. Math.}}, to appear,
\arx{2304.01667v3}. We follow the numbering of the accepted version.

\bibitem{PM}
G. Pisier, A note on \(C^*\)-algebras with lifting property,
\arx{2507.06177}, 2025.

\bibitem{R}
J. Roydor, \(C^*(\mathbb{F}_2\times\mathbb{F}_2)\) fails the local lifting
property, \arx{2611.31147}, 2026.

\end{thebibliography}
\end{document}